\documentclass[12pt,reqno]{amsart}

\usepackage{a4wide}
\usepackage{hyperref}
\usepackage[inline]{enumitem}

\usepackage{tikz}
\usetikzlibrary{decorations.pathreplacing, tikzmark}
\usetikzlibrary{positioning}

\newtheorem{theorem}[subsection]{Theorem}
\newtheorem{lemma}[subsection]{Lemma}

\newtheorem{proposition}[subsection]{Proposition}
\newtheorem*{proposition*}{Proposition}
\newtheorem*{lemma*}{Lemma}
\newtheorem*{claim*}{Claim}

\providecommand{\Z}{\mathbb{Z}}
\providecommand{\N}{\mathbb{N}}
\providecommand{\C}{\mathbb{C}}

\providecommand{\F}{\mathbb{F}}
\providecommand{\T}{\mathbb{T}}

\DeclareMathOperator*{\E}{\mathbb{E}}
\DeclareMathOperator*{\PP}{\mathbb{P}}

\providecommand{\wh}{\widehat}

\newcommand{\dd}{\,\mathrm{d}}

\providecommand{\Inv}{\mathop{\rm Inv}\nolimits}
\providecommand{\supp}{\mathop{\rm supp}\nolimits}

\renewcommand{\Im}{\mathop{\rm Im}\nolimits}

\numberwithin{equation}{section}

\newcounter{constcntbig} 
\newcounter{constcntlittle} 

\makeatletter
\newcommand{\newconstbig}[1]{%
    \refstepcounter{constcntbig}%
    \hypertarget{const:#1}{\mbox{}}%
    \protected@write\@auxout{}%
        {\string\newlabel{const:#1}{{\arabic{constcntbig}}{\thepage}}}%
    C_{\arabic{constcntbig}}%
}
\makeatother
\makeatletter
\newcommand{\newconstlittle}[1]{%
    \refstepcounter{constcntlittle}%
    \hypertarget{const:#1}{\mbox{}}%
    \protected@write\@auxout{}%
        {\string\newlabel{const:#1}{{\arabic{constcntlittle}}{\thepage}}}%
    c_{\arabic{constcntlittle}}%
}
\makeatother

\newcommand{\refconstlittle}[1]{%
    \hyperlink{const:#1}{c_{\ref{const:#1}}}%
}
\newcommand{\refconstbig}[1]{%
    \hyperlink{const:#1}{C_{\ref{const:#1}}}%
}

\begin{document}

\title{Wiener-Pitt sets for compact Boolean groups}

\begin{abstract}
We show that there in an infinite compact set $K\subset \C$ such that if $G$ is a compact Abelian group in which every non-identity element has order $2$, $\Gamma$ is its dual group, and $\mu \in M(G)$ has $\wh{\mu}(\Gamma) \subset K$ then the spectrum of $\mu$ as an element of the algebra $M(G)$ is equal to $\overline{\wh{\mu}(\Gamma)}$.  This paper is a continuation of investigations started in \cite{ohrwoj::}.
\end{abstract}

\author{Przemys{\l}aw Ohrysko}
\address{University of Warsaw, Institute of Mathematics, Banacha 2A, 02-097 Warsaw, Poland}
\email{p.ohrysko@gmail.com}
\author{Tom Sanders}
\address{Institute of Mathematics, University of Oxford, United Kingdom}
\email{tom.sanders@maths.ox.ac.uk}
\author{Micha{\l} Wojciechowski}
\address{Institute of Mathematics, Polish Academy of Sciences, 00-656 Warszawa, Poland}
\email{miwoj.impan@gmail.com}

\maketitle

\section{Introduction}

For $G$ a locally compact Hausdorff Abelian group, $M(G)$ denotes the commutative Banach algebra of finite, regular, complex-valued Borel measures on $G$ under convolution.  For $H \leq G$ a closed subgroup write $\mu_H$ for the Haar probability measure on $H$ extended to be a measure on $M(G)$. The spectrum of $\mu \in M(G)$ is the set
\begin{equation*}
\sigma(\mu):=\{\lambda \in \C: \mu - \lambda \mu_{\{0_G\}}\text{ is not invertible}\}
\end{equation*}
where $\mu_{\{0_G\}}$ is the identity of $M(G)$.  We write $\Delta(M(G))$ for the Gelfand space of $M(G)$, that is the set of $\C$-linear maps $M(G) \rightarrow \C$ that are multiplicative and take $\mu_{\{0_G\}}$ to $1$. Then
\begin{equation*}
\sigma(\mu)=\{\chi(\mu): \chi \in \Delta(M(G))\}.
\end{equation*}

When we say that a locally compact Hausdorff Abelian group $\Gamma$ is a dual group of $G$ we always have in mind a particular pairing
\begin{equation*}
\langle \cdot, \cdot \rangle: G \times \Gamma \rightarrow S^1:=\{z \in \C: |z|=1\}
\end{equation*}
which is jointly continuous; a homomorphism in each argument; and non-degenerate, meaning if $\langle x,\gamma\rangle =1$ for all $\gamma \in \Gamma$ then $x=0_G$, and if $\langle x,\gamma\rangle=1$ for all $x \in G$ then $\gamma=1_\Gamma$. For example $\Z$ is a dual group of $\T$ via the pairing $(\theta,z) \mapsto \exp(2\pi i \theta z)$.

Given a dual group $\Gamma$ of $G$, for $\mu \in M(G)$ define its Fourier-Stieltjes transform to be
\begin{equation*}
\widehat{\mu}(\gamma):=\int{\langle -x,\gamma\rangle \dd\mu(x)} \text{ for all } \gamma \in \Gamma.
\end{equation*}
For each $\gamma \in \Gamma$ the map $M(G)\rightarrow \C; \mu \mapsto \widehat{\mu}(\gamma)$ is in $\Delta(M(G))$ and so $\sigma(\mu) \supset \widehat{\mu}(\Gamma)$.

The spectrum of any element of a Banach algebra is a compact subset of $\C$ and so closed and hence $\sigma(\mu) \supset \overline{\widehat{\mu}(\Gamma)}$; following Zafran \cite[p618]{zaf::} we say that $\mu$ has \textbf{natural spectrum} if $\sigma(\mu)=\overline{\widehat{\mu}(\Gamma)}$.

When $G$ is discrete all elements of $\Delta(M(G))$ arise in the form $\mu \mapsto \wh{\mu}(\gamma)$ for some $\gamma \in \Gamma$ so all measures are natural. The Wiener-Pitt phenomenon is the fact that if $G$ is not discrete then there are measures that are not natural. A short proof of this is given in \cite{gra::3}; we shall return to this proof later.

In this paper we are interested in compact sets $K \subset \C$ such that if $\mu \in M(G)$ and $\wh{\mu}(\Gamma) \subset K$ then $\mu$ has natural spectrum -- we call such a set a \textbf{$G$-Wiener-Pitt set}. Interest in these was initiated in \cite{ohrwoj::} where it was noted that any finite set $K$ is a $G$-Wiener-Pitt set for all $G$.

In the case of the circle group $\T$ with dual group $\Z$ (and the usual pairing) it was shown that there is an uncountable $\T$-Wiener-Pitt set in \cite[Theorem 2]{ohrwoj::}. One of the key tools in the proof of this result is the resolution of the Littlewood conjecture, independently found by Konyagin \cite{kon::} and McGehee, Pigno, and Smith \cite{mcgpigsmi::}. Those proofs extend to the case when $G$ is connected and so in \cite[Problem 5, p138]{ohrwoj::} the authors ask if there are infinite Wiener-Pitt sets for the Cantor group, where (the analogue of) Littlewood's conjecture does not hold.

A \textbf{Boolean group} is a group in which every element has order $2$.  All Boolean groups are Abelian, and this Abelian group equipped with the scalar multiplication $\lambda.x=0_G$ if $\lambda=0_{\F_2}$ and $\lambda.x=x$ if $\lambda=1_{\F_2}$ is an $\F_2$ vector space.

If $G$ is a compact Hausdorff Boolean group with dual group $\Gamma$, then $\Gamma$ is a discrete Boolean group and the pairing $\langle \cdot ,\cdot \rangle :G \times \Gamma \rightarrow S^1$ takes values in $\{\pm 1\}$. In particular this means that $\{x' \in G: \gamma(x')=1\}$ and $\{\gamma' \in \Gamma: \langle x,\gamma'\rangle=1\}$ are subgroups of $G$ and $\Gamma$ respectively of index $2$ (or $1$ if $\gamma$ is the identity, resp.\ $x$ is the identity).  

When $G$ is a compact Hausdorff Boolean group with countable dual group $\Gamma$, then the topology on $G$ is homeomorphic to the Cantor set, though there are other groups with quite different algebra that also have topology homeomorphic to the Cantor set \emph{e.g.\ }$\Z_2$ the $2$-adic integers. 

In this paper we show the following theorem.
\begin{theorem}\label{thm.natural}
There is a monotonically increasing function $\varepsilon:(0,1] \rightarrow (0,1]$ with $\varepsilon(x)^{-1} \leq \exp(\exp(x^{-1-o_{x \rightarrow 0}(1)}))$ such that if $G$ is a compact Hausdorff Boolean group with dual group $\Gamma$, $(a_n)_{n=1}^\infty$ is a sequence of reals in $(0,1]$ with $a_{n+1} \leq \varepsilon (a_n)a_n$, and $\mu \in M(G)$ has $\wh{\mu}(\Gamma) \subset \overline{\{a_n:n\in \N^*\}}$, then $\mu$ has natural spectrum.
\end{theorem}
A result of this type with worse bounds and additional hypotheses on $\mu$ was proved for any compact Hausdorff Abelian group in \cite{Ohrysko:2026aa}.

Examples of Graham \cite{gra::3} show that we must have $\varepsilon(x)^{-1} \rightarrow \infty$ as $x \rightarrow 0$. In particular, since $\varepsilon$ is monotonic if we did not have $\varepsilon(x) \rightarrow 0$ as $x \rightarrow 0$ then there would be some $c>0$ such that $\varepsilon(x)>c$ for all $x$.

Now, suppose that $G$ is an infinite compact Hausdorff Boolean group with dual group $\Gamma$. Then $\Gamma$ is infinite and so contains an infinite $\F_2$-independent set $\gamma_1,\gamma_2,\dots$. As in \cite[(D), p312]{gra::3} (assuming, as we may, that $c\leq 1$) there is a Riesz product $\rho \in M(G)$ with 
\begin{equation*}
\wh{\rho}\left(\sum_{s \in S}{\gamma_s}\right)=c^{|S|} \text{ for all finite }S \subset \N^*, \text{ and } \wh{\rho}(\gamma)=0 \text{ otherwise.}
\end{equation*}
Defining $a_n:=c^n$ we have $\wh{\rho}(\Gamma) \subset \overline{\{a_n: n \in \N_0\}}$.

If $\rho$ had natural spectrum then $c$ would be isolated and so by the holomorphic functional calculus (\emph{e.g.\ }\cite[Theorem 10.28, p263]{Rudin:1991aa}) there would be $\nu \in M(G)$ with $\wh{\nu}(\gamma)=1$ if and only if $\gamma=\gamma_j$ for some $j$, but this violates Proposition \ref{prop.ac} (or, equivalently, see \cite[Remark (iii), p313]{gra::3}). This contradiction shows the non-existence of such a $c$.

\subsection*{Notation} We use big-$O$ notation in the usual way in the paper, but also absolute constants $C_1,C_2,\dots> 1$ and $c_1,c_2,\dots \in (0,1)$. All of the absolute constants could be calculated. We give them names to help make clear the dependencies in some proofs, and in particular that those dependencies are not circular.

\subsection*{AI declaration} The paper was written in April 2026, at which time ChatGPT was used to check for errors and to help with LaTeX. Since then, we have used ChatGPT to check for further errors and found one local error in the definition of $\tau$ in the proof of Theorem 3.2 which we have corrected. We have also auto-formalised the results of the paper in Lean using Aristotle. 

\section{M{\'e}la's theorem and the proof of the main result}

Given a function $f:X \rightarrow \C$ we write $f_\Z:X \rightarrow \C$ taking $x \in X$ to the integer nearest to $f(x)$, taking the larger of the two if there is a tie. We say $f$ is \textbf{$\epsilon$-almost-integer-valued} if $\|f-f_\Z\|_\infty \leq \epsilon$. 

In \cite[Th{\'e}or{\`e}me 1(a), p132]{mel::} M{\'e}la proved the following result. 
\begin{theorem}\label{thm.mela}
Suppose that $G$ is a locally compact Hausdorff Abelian group, $M \geq 1$, $\mu \in M(G)$ has $\|\mu\|\leq M$, and $\wh{\mu}$ is $(1+\sqrt{2})^{-(M+2)}$-almost-integer-valued.  Then there is $\nu \in M(G)$ with $\widehat{\nu}=(\widehat{\mu})_\Z$.
\end{theorem}
We have rephrased the above in our language and also extended it from idempotent measures to measures whose Fourier-Stieltjes transform is integer-valued. This extension follows by the same arguments, as noted in \cite[\S1.5, p132]{mel::}.

For our application we need a version M{\'e}la's theorem with a bound on $\|\nu\|$, and we shall prove the following.
\begin{theorem}\label{thm.main}
Suppose $G$ is a compact Hausdorff Boolean group, $M \geq 1$, $\delta \in (0,1]$, $\mu \in M(G)$ has $\|\mu \| \leq M$ and $\wh{\mu}$ is $(\delta/2)^{(2M)^{\newconstbig{main}M}}$-almost-integer-valued. Then there is $\nu \in M(G)$ with $\widehat{\nu}=(\widehat{\mu})_\Z$ and $\|\nu\| \leq M+\delta$.
\end{theorem}
M{\'e}la's theorem is true for general locally compact Hausdorff Abelian groups, but we have only shown the above for those which are also Boolean.

\begin{proof}[Proof of Theorem \ref{thm.natural} assuming Theorem \ref{thm.main}] Suppose that $(a_n)_{n=1}^\infty$ is a decreasing sequence of elements in $(0,1]$ with $a_{n+1}^{-1} \geq \exp(a_n^{-2})$ for all $n \in \N^*$. Then there is an absolute $\newconstlittle{cd}>0$ such that
\begin{equation}\label{eqn.sequenceest}
\frac{\refconstlittle{cd}}{\log 2a_n^{-1}}\leq \prod_{j=1}^{n-1}{a_j} \text{ for all }n\in \N^*.
\end{equation}
Let $\varepsilon:(0,1] \rightarrow (0,1]$ be defined by
\begin{equation*}
 \varepsilon(x)^{-1}=\exp(\exp(4x^{-1}\log_2^3(2x^{-1})))
\end{equation*}
so that $\varepsilon(x)$ is a monotonically increasing function $(0,1] \rightarrow (0,1]$, and suppose that $(a_n)_{n=1}^\infty$ is a sequence of elements of $(0,1]$ such that $a_{n+1}\leq a_n\varepsilon(a_n)$ for all $n \in \N^*$. Then
\begin{equation}\label{eqn.checked}
a_{n+1}^{-1} \geq \exp(a_n^{-2}) \text{ and }a_n^{-1} \geq 2^{2^{2^n}} \text{ for all }n \in \N^*.
\end{equation}
Suppose that $\mu \in M(G)$ has $\wh{\mu}(\Gamma) \subset \overline{\{a_n: n \in \N^*\}}$. We may assume that $\wh{\mu}(\gamma)=\overline{\{a_n: n \in \N^*\}}$, since otherwise we can simply remove elements from the sequence $a_n$ that do not arise in $\wh{\mu}(\Gamma)$. If we leave only finitely many $a_n$s then the result follows from the observation that finite sets are Wiener-Pitt sets \cite[p117]{ohrwoj::}; otherwise the monotonicity of $\varepsilon$ ensures that the resulting sequence continues to satisfy the required recurrence. 

Write
\begin{equation*}
\Lambda_n:=\{\gamma \in \Gamma: \widehat{\mu}(\gamma)=a_{n}\}.
\end{equation*}
These are disjoint sets since $(a_n)_{n=1}^\infty$ is strictly decreasing. Our aim is extract the sets $\Lambda_n$  then reconstruct $\mu$ as a limit in $M(G)$ from these sets. There is a rather general way to extract sets in similar (though different) situations in \cite[Proposition 1.9]{woj::0}, but the dependencies of that work are not good enough to allow reconstruction of $\mu$. Instead we will use our variant of M{\'e}la's theorem (Theorem \ref{thm.main}).

To use Theorem \ref{thm.main} we should like to start by considering $a_1^{-1}\mu$ which is $1$ on $\Lambda_1$, and at most $\frac{a_2}{a_1}$ elsewhere. We can make $\frac{a_2}{a_1}$ as small as we like, but not necessarily so in terms of $\|\mu\|$. To get around this we have to start applying Theorem \ref{thm.main} at $\Lambda_d$ for some large $d$ which may depend on $\|\mu\|$:

Let $d \in \N^*$ be chosen so that
\begin{equation}\label{eqn.dch}
4^n\refconstlittle{cd}^{-1}\varepsilon(a_n)\log 2a_n^{-1} \leq \left(\frac{1}{2}\right)^{(2M_n)^{\refconstbig{main}M_n}} \text{ for all }n \geq d,
\end{equation}
where
\begin{equation}\label{eqn.mn}
M_n:=\refconstlittle{cd}^{-1}2^n((\|\mu\|+1)^n+1)a_n^{-1}\log 2a_n^{-1}.
\end{equation}
To see that this is possible takes a little verification using (\ref{eqn.checked}):
\begin{equation*}
2^n(\|\mu\|+1)^n \leq (\log_2 \log_2a_n^{-1})^{\log_22(\|\mu\|+1)} \text{ and } \log 2M_n =O((\|\mu\|+1)\log 2a_n^{-1}),
\end{equation*}
and so there is some $C=C(\|\mu\|)>1$ such that
\begin{equation*}
\left(\frac{1}{2}\right)^{(2M_n)^{\refconstbig{main}M_n}} \geq \exp(-\exp(Ca_n^{-1}(\log^22a_n^{-1})(\log_2 \log_2a_n^{-1})^{C}));
\end{equation*}
and on the other hand there is some other absolute constant $c>1$ such that
\begin{equation*}
4^n\refconstlittle{cd}^{-1}\varepsilon(a_n)\log 2a_n^{-1} \leq \exp(-\exp(ca_n^{-1}\log^3_2(2a_n^{-1}))).
\end{equation*}
Since $a_n$ tends to $0$ monotonically as $n \rightarrow \infty$, a $d$ of the required form exists.

We now remove the part of $\mu$ corresponding to the $\Lambda_i$s that we cannot (at this stage) control. Write
\begin{equation*}
p_d(x):=x\prod_{i=1}^{d-1}{(a_i-x)},\nu :=p_d(\mu), \text{ and }\alpha_n:=p_d(a_n)\text{ for all }n \in \N^*.
\end{equation*}
Then
\begin{equation*}
\|\nu\| \leq (\|\mu\|+1)^d \text{ and }\alpha_n=0 \text{ for all } 1 \leq n \leq d-1,
\end{equation*}
and in view of (\ref{eqn.checked}) and (\ref{eqn.sequenceest}) we have
\begin{equation}\label{eqn.polyequiv}
\frac{\refconstlittle{cd}a_n}{2^{d-1}\log 2a_n^{-1}}\leq \frac{a_n}{2^{d-1}}\prod_{j=1}^{d-1}{a_j} \leq \alpha_n \leq 2^{d-1}a_n \text{ for all }n \geq d.
\end{equation}
In view of the preceding and the choice of $d$ in (\ref{eqn.dch}) we have
\begin{equation}\label{eqn.implication}
\frac{\alpha_{n+1}}{\alpha_n} \leq 4^{d-1}\refconstlittle{cd}^{-1}\varepsilon(a_n)\log 2a_n^{-1} \leq \left(\frac{1}{2}\right)^{(2M_n)^{\refconstbig{main}M_n}} \text{ for all }n \geq d.
\end{equation}
In particular $\alpha_{n+1} \leq \frac{1}{2}\alpha_n<\alpha_n$ for $n\geq d$ and so $p_d$ is injective on $\{a_n: n \geq d\}$ and $p_d(a_n)=0$ for $1 \leq n \leq d-1$, so
\begin{equation*}
\Lambda_n= \{\gamma \in\Gamma: \widehat{\nu}(\gamma)=\alpha_n\}\text{ for }n \geq d.
\end{equation*}
We shall show by induction that for all $n \geq d$ there is $\nu_n \in M(G)$ with
\begin{equation}\label{eqn.inductiveclaim}
\widehat{\nu_n}=1_{\Lambda_n}\text{ and }\|\nu_n\| \leq \alpha_n^{-1}2^{n-d}(\|\nu\|+1).
\end{equation}
At step $n \geq d$, having defined $\nu_d$, \dots, $\nu_{n-1}$, satisfying (\ref{eqn.inductiveclaim}), let
\begin{equation*}
\sigma_{n}:=\alpha_{n}^{-1}(\nu - \alpha_d\nu_d-\dots - \alpha_{n-1}\nu_{n-1})
\end{equation*}
with the usual convention that the empty sum is $0$. Then by the inductive hypothesis
 \begin{align}
\nonumber  \|\sigma_n\| & \leq \alpha_n^{-1}(\|\nu\|+\alpha_d\|\nu_d\|+\dots + \alpha_{n-1}\|\nu_{n-1}\|)\\ \nonumber & \leq \alpha_n^{-1}((1+1+2+\cdots + 2^{n-d-1})\|\nu\| + (1+2+\cdots + 2^{n-d-1})) \\ \label{eqn.insert} &\leq \alpha_{n}^{-1}(2^{n-d}(\|\nu\|+1)-1)\\
\nonumber & \leq \refconstlittle{cd}^{-1}2^{n-1}((\|\mu\|+1)^{d}+1)a_n^{-1}\log 2a_n^{-1}\leq M_n.
 \end{align}
 By design $\wh{\sigma_n}$ is $\frac{\alpha_{n+1}}{\alpha_n}$-almost-integer-valued, and hence by (\ref{eqn.implication}) we may apply Theorem \ref{thm.main} to $\sigma_n$ with the Theorem's $\delta$ equal to $1$, to get $\nu_n$ with 
 \begin{equation*}
 \widehat{\nu_{n}}=(\widehat{\sigma_{n}})_\Z=1_{\Lambda_n}\text{ and } \|\nu_n\| \leq \|\sigma_n\|+1.
 \end{equation*}
 Inserting the bound from (\ref{eqn.insert}) for $\|\sigma_n\|$ we complete the inductive claim (\ref{eqn.inductiveclaim}) and hence the induction as the base case of $n=d$ has a vacuous assumption.

With the sets $\Lambda_d,\Lambda_{d+1},\dots$ understood we now turn to reconstructing $\mu$. For $n \geq d$ write $\tau_n:=a_d\nu_d+\cdots + a_{n}\nu_{n}$, and suppose $k \in \N^*$. Since the sets $\Lambda_j$ are disjoint we have
\begin{equation*}
\tau_n^{(k)}=a_d^k\nu_d+\cdots + a_n^k\nu_n,
\end{equation*}
where $\tau_n^{(k)}$ denotes the $k$-fold convolution of $\tau_n$ with itself. From (\ref{eqn.mn}) and (\ref{eqn.checked}) we have
\begin{equation*}
\|a_n^k\nu_n\| \leq a_n^k(M_n+1)\leq a_n^{k-1}\log^{O(1)} 2a_n^{-1},
\end{equation*}
where the $O(1)$-term may depend on $\|\mu\|$. Since $a_n \leq 2^{-n}$ we conclude that $\tau_n^{(k)}$ converges in $M(G)$ provided $k>2$.

In particular, let $\kappa \in M(G)$ be such that $\tau_n^{(3)} \rightarrow  \kappa$. $\kappa(\gamma)=\wh{\mu}(\gamma)^3$ for all $\gamma \in \Lambda_d \cup \Lambda_{d+1} \cup \cdots$, and hence the measure $\rho_n:=\mu^{(3)}-\kappa + \tau_n^{(3)} \rightarrow \mu^{(3)}$ and $\rho_n$ has a Fourier-Stieltjes transform taking values in $\{a_1^3,\dots,a_n^3\}$.

Let $q_n$ be a polynomial with roots $\{a_1^3,\dots,a_n^3\}$ so that $q_n(\rho_n)=0$ and hence $\chi(q_n(\rho_n))=q_n(\chi(\rho_n))$ for all $\chi \in \Delta(M(G))$. It follows that $\{\chi(\rho_n): \chi \in \Delta(M(G))\} \subset \{a_1^3,\dots,a_n^3\}$. Moreover, for every $\chi \in \Delta(M(G))$ we have $\chi(\rho_n) \rightarrow \chi(\mu)^3$ and hence $\chi(\mu)^3 \in \overline{\{a_n^3: n \in\N^*\}}$. It follows that $\chi(\mu) = 0$ or we have $\chi(\mu)^3=a_n^3$ for some $n$. 

Finally, the same argument for $k=4$ shows that for every $\chi \in \Delta(M(G))$ we have $\chi(\mu)=0$ or $\chi(\mu)^4=a_m^4$ for some $m$. Together this gives $a_n^{12}=a_m^{12}$, and hence $a_n=a_m$ since $a_n,a_m>0$. But then $\chi(\mu)=\chi(\mu)^4/\chi(\mu)^3=a_n^4/a_n^3=a_n$.  We conclude that $\{\chi(\mu): \chi \in \Delta(M(G))\} \subset \overline{\{a_n: n\geq 1\}}$ and hence $\mu$ has natural spectrum as required.
\end{proof}

\section{The proof of Theorem \ref{thm.main}}

Much of the paper concerns functions that are almost-integer-valued and we collect some of their basic properties below.
\begin{lemma}[Properties of almost-integer-valued functions] Suppose that $f,g:\Gamma \rightarrow \C$. 
\begin{enumerate}[label=(\roman*)]
\item\label{aiv1} If $f$ is $\epsilon$-almost-integer-valued then $f$ is $\epsilon'$-almost-integer-valued whenever $\epsilon'\geq \epsilon$.
\item\label{aiv3} If $g$ is integer-valued then $\|f-f_\Z\|_\infty \leq \|f-g\|_\infty$.
\item\label{aiv2} If $f$ is $\epsilon$-almost-integer-valued and $g$ is $\epsilon'$-almost-integer-valued, then $f+g$ is $(\epsilon +\epsilon')$-almost-integer-valued.
\item\label{aiv4} If $f$ and $g$ are $\epsilon$-almost-integer-valued for some $\epsilon<\frac{1}{4}$, then $(f+g)_\Z=f_\Z+g_\Z$.
\item\label{aiv5} If $f$ is $\epsilon$-almost-integer-valued and $\|f\|_\infty>\epsilon$, then $\|f\|_\infty\geq 1-\epsilon$.
\end{enumerate}
\end{lemma}
\begin{proof}
\ref{aiv1} is immediate. For \ref{aiv3}, since $f_\Z(\gamma)$ is a closest integer to $f(\gamma)$, and $g(\gamma)$ is an integer, we have $|f(\gamma)-f_\Z(\gamma)| \leq |f(\gamma)-g(\gamma)|$ giving the claim. For \ref{aiv2} we have, first by \ref{aiv3},
\begin{equation*}
\|(f+g) - (f+g)_\Z\|_\infty \leq \|(f+g) - (f_\Z+g_\Z)\|_\infty \leq \|f - f_\Z\|_\infty + \|g - g_\Z\|_\infty \leq \epsilon + \epsilon'
\end{equation*}
 so $f+g$ is $(\epsilon+\epsilon')$-almost-integer-valued.  For \ref{aiv4} we can use the triangle inequality and the previous to get that
\begin{equation*}
\|(f+g)_\Z - (f_\Z+g_\Z)\|_\infty \leq \|(f+g) - (f+g)_\Z\|_\infty + \|(f+g) - (f_\Z+g_\Z)\|_\infty \leq 4\epsilon<1.
\end{equation*}
Since the left-most term is an integer we conclude it is $0$ and hence $(f+g)_\Z=f_\Z+g_\Z$ as claimed. Finally, for \ref{aiv5} let $\gamma \in \Gamma$ have $|f(\gamma)| > \epsilon$. Then
\begin{equation*}
|f_\Z(\gamma)| \geq |f(\gamma)| - |f(\gamma)-f_\Z(\gamma)|>0
\end{equation*}
and $f_\Z(\gamma)$ is an integer, so $|f_\Z(\gamma)| \geq 1$ and hence
\begin{equation*}
|f(\gamma)| \geq |f_\Z(\gamma)| - |f(\gamma)-f_\Z(\gamma)|\geq 1-\epsilon.
\end{equation*}
The result is proved.
\end{proof}

\subsection*{The Fourier algebra $B(\Gamma)$ and a translation of Theorem \ref{thm.main}} For $G$ a locally compact Hausdorff Abelian group with dual group $\Gamma$ we write $B(\Gamma)$ for the algebra of functions $f:\Gamma \rightarrow \C$ for which there is $\mu \in M(G)$ such that $f(\gamma)=\wh{\mu}(\gamma)$ for all $\gamma \in \Gamma$ and norm $\|f\|_{B(\Gamma)}:=\|\mu\|$. The multiplication and addition is pointwise.

The map $M(G) \rightarrow B(\Gamma); \mu \mapsto \wh{\mu}$ is an isometric isomorphism of Banach algebras, and Theorem \ref{thm.main} is translated into a theorem about $B(\Gamma)$ as follows:

\begin{theorem}\label{thm.maindual}
Suppose $G$ is a compact Hausdorff Boolean group with dual group $\Gamma$,  $M \geq 1$, $\delta \in (0,1]$, and $f \in B(\Gamma)$ has $\|f \|_{B(\Gamma)} \leq M$ and is $(\delta/2)^{(2M)^{\refconstbig{main}M}}$-almost-integer-valued. Then $f_\Z \in M(G)$ and $\|f_\Z\|_{B(\Gamma)} \leq M+\delta$.
\end{theorem}

To prove this we will need three result which we shall prove later. The first captures in a quantitative way the fact that functions in $B(\Gamma)$ are continuous. Since $\Gamma$ is discrete, all functions are continuous so what we really mean is it finds a large subgroup relative to which the function does not vary very much:
\begin{proposition*}[Proposition \ref{prop.qc}]
Suppose $G$ is a compact Hausdorff Boolean group with dual group $\Gamma$, $M \geq 1$, $\eta \in (0,1]$, $\epsilon \leq 1/8$, $V \leq \Gamma$ is finite, and $f \in B(\Gamma)$ has $\|f\|_{B(\Gamma)} \leq M$ and is $\epsilon$-almost-integer-valued.  Then there is a subgroup $U \leq V$ with $|V/U| \leq (2\eta^{-1})^{(2M)^{\refconstbig{qc}}}$ such that $f \ast \mu_U$ is $(\epsilon+\eta)$-almost-integer-valued.
\end{proposition*}
The proof of this is in \S\ref{sec.qc}. At a first pass take $V=\Gamma$. Generating the subgroup we will eventually use for $V$ is then the purpose of the next two results.
\begin{lemma*}[Lemma \ref{lem.acweird}]
Suppose that $G$ is a compact Hausdorff Boolean group with dual group $\Gamma$, $M \geq 1$, $d \geq 1$, $\epsilon \leq \exp(-\refconstbig{s}M)$, $f \in B(\Gamma)$ has $\|f\|_{B(\Gamma)} \leq M$ and is $\epsilon$-almost-integer-valued, and $\supp f_\Z$ contains $d$ $\F_2$-linearly independent elements. Then $\supp f_\Z$ contains at least $\frac{1}{2}\exp(\refconstlittle{weird}d/M^2)$ elements.
\end{lemma*}
\begin{proposition*}[Proposition \ref{prop.bgstruct}]
Suppose that $G$ is a compact Hausdorff Boolean group with dual group $\Gamma$, $M \geq 1$, $\epsilon \leq \exp(-\refconstbig{s}M)$, $U\leq \Gamma$ is finite, and $f \in B(\Gamma)$ has $\|f\|_{B(\Gamma)} \leq M$ and is $\epsilon$-almost-integer-valued. Then there is $V \leq U$ such that $\|f \ast \mu_V\|_\infty \geq \exp(-\refconstbig{t}M^2)$ and $|V| \geq \exp(-\refconstbig{r}M^2)|U\cap \supp f_\Z|$.
\end{proposition*}
The proofs of these last two results are in \S\ref{sec.con}, and having recorded these three results we turn to our proof of Theorem \ref{thm.maindual}.

The basic idea is to try to write
\begin{equation*}
f=(f-f \ast \mu_V) + f \ast \mu_V
\end{equation*}
in such a way that $f-f\ast \mu_V$ and $f \ast \mu_V$ are almost-integer-valued (if one is, then both are). If we then have
\begin{equation}\label{eqn.split}
\|(f-f \ast \mu_V)_\Z\|_{B(\Gamma)} \leq \|f - f \ast \mu_V\|_{B(\Gamma)} +o(1) \text{ and } \|(f \ast \mu_V)_\Z\|_{B(\Gamma)} \leq \|f \ast \mu_V\|_{B(\Gamma)} +o(1), 
\end{equation}
we can bound $\|f_\Z\|_{B(\Gamma)}$ using $f_\Z=(f-f \ast \mu_V)_\Z+ (f \ast \mu_V)_\Z$, which is true if the functions involved are close enough to being integer-valued.

We arrange (\ref{eqn.split}) by an induction on $\|\cdot \|_{B(\Gamma)}$, but for this to work we need both $f-f\ast \mu_V$ and $f \ast \mu_V$ to be `non-trivial'.

To produce $V$ we use Proposition \ref{prop.bgstruct} to find a subgroup with which $f$ correlates and then pass to a subgroup of this using Proposition \ref{prop.qc} to make $f \ast \mu_V$ almost-integer-valued. The fact that $f$ correlates with the original subgroup ensures that $f \ast \mu_V$ is `non-trivial'.

If $\supp f_\Z$ is very large then it turns out that $f-f \ast \mu_V$ is also `non-trivial' and the induction can proceed. If it is not, then we can use Lemma \ref{lem.acweird} to show that it must be quite structured and we analyse $f \ast \mu_V$ directly to complete the proof.

We turn now to the details.

\begin{proof}[Proof of Theorem \ref{thm.maindual}]
Define a function of $\delta \in (0,1]$ and $m \in \N^*$ by
\begin{equation*}
\varepsilon(m,\delta):=(\delta/2)^{(2m!)^{\newconstbig{test}}}
\end{equation*}
for some absolute $\refconstbig{test}>1$ chosen such that for all $\delta \in (0,1]$ and $m \in \N^*$ we have
\begin{equation}\label{eqn.genup}
\varepsilon(m,\delta) \leq \min\left\{ \exp\left(-\frac{\refconstbig{s}}{2}m\right), \frac{1}{2}\exp\left(-\frac{\refconstbig{t}}{4}(m+1)^2\right)\right\},
\end{equation}
and
\begin{equation}\label{eqn.recurseup}
\varepsilon(m+1,\delta) \leq \delta \left((4\varepsilon(m,\delta/2)^{-1})^{(m+1)^{\refconstbig{qc}}}  \exp\left(\frac{\refconstbig{r}}{4}(m+1)^2\right)+1\right)^{-\frac{1}{4\refconstlittle{weird}}(m+1)^2}.
\end{equation}
It will be convenient to also write
\begin{equation*}
N(m+1):= (4\varepsilon(m,\delta/2)^{-1})^{(m+1)^{\refconstbig{qc}}}  \exp\left(\frac{\refconstbig{r}}{4}(m+1)^2\right)+1
\end{equation*}
and
\begin{equation*}
d(m+1):=\frac{1}{4\refconstlittle{weird}}(m+1)^2\log_2 2N(m+1).
\end{equation*}

For $m\geq 1$ a natural number let $P(m)$ be the claim that for all compact Hausdorff Boolean groups $G$ with dual groups $\Gamma$, $\delta \in (0,1]$, and $f$ with $\|f\|_{B(\Gamma)} \leq \frac{1}{2}m$ if $f$ is $\varepsilon(m,\delta)$-almost-integer-valued then $f_\Z \in B(\Gamma)$ and $\|f_\Z\|_{B(\Gamma)} \leq \|f\|_{B(\Gamma)} +\delta$. If we prove this for all $m \in \N^*$ then the theorem follows. The case $P(1)$ is trivial since $\varepsilon(1,\delta)<\frac{1}{2}$ and so $f_\Z \equiv 0$.

Suppose that we have proved $P(m)$, and $G$ is a compact Hausdorff Boolean group with dual group $\Gamma$, $\delta \in (0,1]$, and $f$ has $\|f\|_{B(\Gamma)} \leq \frac{1}{2}(m+1)$ and is $\varepsilon(m+1,\delta)$-almost-integer-valued.  Let $\mu \in M(G)$ be such that $f=\wh{\mu}$ and assume, as we certainly may, that $f_\Z\not \equiv 0$.

For a function $h:\Gamma \rightarrow \C$ write
\begin{equation*}
\Inv(h):=\{\lambda \in \Gamma: h(\lambda+\gamma)=h(\gamma) \text{ for all }\gamma \in \Gamma\}.
\end{equation*}
\begin{claim*} It is enough to show the conclusion under the additional hypothesis that $\Inv(f_\Z)$ is trivial.
\end{claim*}
\begin{proof}
First note that $\Inv(f_\Z) \leq \Gamma$, and since $\Gamma$ is a vector space over $\F_2$, and so in particular a vector space, there is a subspace $V \leq \Gamma$ such that $V \oplus \Inv(f_\Z)=\Gamma$.

The \hypertarget{def.ann}{annihilator} of a set $\Lambda \subset \Gamma$ is the closed subgroup
\begin{equation*}
\Lambda^\perp:=\{x \in G: \langle x,\lambda\rangle=1 \text{ for all }\lambda \in \Lambda\}.
\end{equation*}
With this notation let $\nu:=\mu \ast \mu_{V^\perp}$ and $g:=\wh{\nu}=f1_V$. Then $\|g\|_{B(\Gamma)}\leq \|f\|_{B(\Gamma)} \leq \frac{1}{2}(m+1)$ and $g$ is $\varepsilon(m+1,\delta)$-almost-integer-valued.

Suppose that $\lambda \in \Inv(g_\Z)$. Since $f_\Z\not \equiv 0$ we have $g_\Z \not \equiv 0$, which coupled with $\supp g_\Z \subset V$ ensures $\Inv(g_\Z) \subset V$. For each $\gamma \in \Gamma$ there is $\gamma' \in \Inv(f_\Z)$ such that $\gamma+\gamma' \in V$, and hence
\begin{equation*}
f_\Z(\gamma)=f_\Z(\gamma+\gamma')=g_\Z(\gamma+\gamma')=g_\Z(\lambda + \gamma+\gamma')=f_\Z(\lambda+\gamma+\gamma')=f_\Z(\lambda+\gamma).
\end{equation*}
It follows that $\lambda \in \Inv(f_\Z)$ and hence $\lambda \in V \cap \Inv(f_\Z)$, and so it is trivial.

Now, under the hypothesis of the claim we have shown the required result for such a $g$, so there is $\sigma \in M(G)$ such that $\wh{\sigma}=g_\Z$ and $\|\sigma\| \leq \|g\|_{B(\Gamma)}+\delta \leq \|f\|_{B(\Gamma)} + \delta$. Since $\Gamma=V \oplus \Inv(f_\Z)$ we have $G=V^\perp \oplus \Inv(f_\Z)^\perp$ and there is a continuous projection $\pi:G \rightarrow \Inv(f_\Z)^\perp$.  Define a measure $\tau \in M(G)$ by
\begin{equation*}
\phi \mapsto \int{\phi(\pi(x))\dd\sigma(x)}.
\end{equation*}
Now, suppose that $\gamma \in \Gamma$ so that $\gamma =\lambda+\gamma_0$ for some $\lambda \in V$ and $\gamma_0 \in \Inv(f_\Z)$. Then 
\begin{equation*}
\wh{\tau}(\gamma) = \int{\lambda(\pi(x))\gamma_0(\pi(x))\dd \sigma(x)} = \wh{\sigma}(\lambda)=g_\Z(\lambda)=f_\Z(\lambda)=f_\Z(\gamma).
\end{equation*}
Furthermore, $\|\tau\| \leq \|\sigma\| \leq \|f\|_{B(\Gamma)} + \delta$ as required. The claim is proved.
\end{proof}

Suppose that $\supp f_\Z$ contains at least $d(m+1)$ independent elements. Then by Lemma \ref{lem.acweird} $\supp f_\Z$ contains at least $N(m+1)$ elements and so there is a finite subgroup $U \leq \Gamma$ such that $U\cap \supp f_\Z$ has size at least $N(m+1)$. Since $\varepsilon(m+1,\delta) \leq \exp(-\frac{\refconstbig{s}}{2}(m+1))$, apply Proposition \ref{prop.bgstruct} to get $V_0 \leq U$ such that
\begin{equation*}
\|f\ast \mu_{V_0}\|_\infty\geq \exp\left(-\frac{\refconstbig{t}}{4}(m+1)^2\right) \text{ and } |V_0| \geq \exp\left(-\frac{\refconstbig{r}}{4}(m+1)^2\right)N(m+1).
\end{equation*}
Apply Proposition \ref{prop.qc} with $\eta:=\frac{1}{2}\varepsilon(m,\delta/2)$ to get a subgroup $V_1 \leq V_0$ such that $f \ast \mu_{V_1}$ is $(\varepsilon(m+1,\delta)+\eta)$-almost-integer-valued and
\begin{align*}
|V_1| & \geq (4\varepsilon(m,\delta/2)^{-1})^{-(m+1)^{\refconstbig{qc}}}|V_0|\\ & \geq (4\varepsilon(m,\delta/2)^{-1})^{-(m+1)^{\refconstbig{qc}}}  \exp\left(-\frac{\refconstbig{r}}{4}(m+1)^2\right)N(m+1)>1.
\end{align*}
Since $(f \ast \mu_{V_1}) \ast \mu_{V_0}= f \ast \mu_{V_0}$ we have $\|f \ast \mu_{V_1}\|_\infty \geq \exp(-\frac{\refconstbig{t}}{4}(m+1)^2)>\varepsilon(m+1,\delta)+\eta$. Since $f\ast \mu_{V_1}$ is $(\varepsilon(m+1,\delta)+\eta)$-almost-integer-valued it follows $\|f\ast \mu_{V_1}\|_\infty \geq 1/2$. 

Since $|V_1|>1$ there is $\lambda \in V_1 \setminus \Inv(f_\Z)$ and hence there is $\gamma' \in \Gamma$ such that $f_\Z(\lambda+\gamma') \neq f_\Z(\gamma')$. However, $(f\ast \mu_{V_1})_\Z$ is constant on cosets of $V_1$ and hence there is $\gamma\in \{\gamma',\lambda+\gamma'\}$ such that $f_\Z(\gamma) \neq (f\ast \mu_{V_1})_\Z(\gamma)$. It follows that
\begin{align*}
|f(\gamma)-f \ast \mu_{V_1}(\gamma)| & \geq |f_\Z(\gamma)-(f \ast \mu_{V_1})_\Z(\gamma)| - \|f -f_\Z\|_\infty - \|f\ast \mu_{V_1}-(f \ast \mu_{V_1})_\Z\|_\infty\\ & \geq 1-2\varepsilon(m+1,\delta)-\eta \geq \frac{1}{2}.
\end{align*}
Now we have both
\begin{equation*}
 \|f - f \ast \mu_{V_1}\|_{B(\Gamma)} \geq \|f - f \ast \mu_{V_1}\|_\infty \geq 1/2\text{ and } \|f \ast \mu_{V_1}\|_{B(\Gamma)} \geq \|f \ast \mu_{V_1}\|_\infty \geq 1/2,
\end{equation*}
and
\begin{equation*}
\|f\|_{B(\Gamma)} = \|f - f \ast \mu_{V_1}\|_{B(\Gamma)} + \|f \ast \mu_{V_1}\|_{B(\Gamma)},
\end{equation*}
hence
\begin{equation*}
\|f - f \ast \mu_{V_1}\|_{B(\Gamma)} \leq \frac{1}{2}m\text{ and } \|f \ast \mu_{V_1}\|_{B(\Gamma)}\leq \frac{1}{2}m.
\end{equation*}
Since $f\ast \mu_{V_1}$ is $(\varepsilon(m,\delta)+\eta)$-almost-integer-valued, and $f$ is $\varepsilon(m+1,\delta)$-almost-integer-valued, $f-f \ast \mu_{V_1}$ is $(2\varepsilon(m+1,\delta)+\eta)$-almost-integer-valued. Since $2\varepsilon(m+1,\delta)+\eta \leq \varepsilon(m,\delta/2)$ and we assumed $P(m)$ proved we have $(f-f \ast \mu_{V_1})_\Z, (f \ast \mu_{V_1})_\Z \in B(\Gamma)$ and
\begin{equation*}
\|(f-f \ast \mu_{V_1})_\Z\|_{B(\Gamma)} \leq \|f - f \ast \mu_{V_1}\|_{B(\Gamma)} +\delta/2 
\end{equation*}
and
\begin{equation*}
 \|(f \ast \mu_{V_1})_\Z\|_{B(\Gamma)}\leq \|f \ast \mu_{V_1}\|_{B(\Gamma)}+\delta/2.
\end{equation*}
Since $f_\Z=(f-f \ast \mu_{V_1})_\Z + (f \ast \mu_{V_1})_\Z$ we conclude that
\begin{equation*}
\|f_\Z\|_{B(\Gamma)} \leq \|f - f \ast \mu_{V_1}\|_{B(\Gamma)} +\delta/2 +\|f \ast \mu_{V_1}\|_{B(\Gamma)}+\delta/2 = \|f\|_{B(\Gamma)} + \delta
\end{equation*}
as required.

Thus we may suppose that $\supp f_\Z$ has at most $d(m+1)$ independent elements. Let $\Gamma_1$ be the group generated by $\supp f_\Z$, so that $|\Gamma_1| \leq 2^{d(m+1)}$. The measure $\nu \in M(G)$ defined by
\begin{equation*}
\nu:=\sum_{\gamma \in \supp f_\Z}{f_\Z(\gamma)\langle x,\gamma\rangle \mu_G}
\end{equation*}
has $\wh{\nu}=f_\Z$ and there is a trigonometric polynomial $\phi \in C(G)$ such that $\int{\phi \dd \nu}=\|\nu\|$. Now, recalling the notation for \hyperlink{def.ann}{annihilators},
\begin{equation*}
\left|\int{\phi \ast \mu_{\Gamma_1^\perp}\dd \mu}-\int{\phi  \ast \mu_{\Gamma_1^\perp}\dd\nu}\right|=\left|\sum_{\gamma \in \Gamma_1}{\wh{\phi}(\gamma)(f(\gamma)-f_\Z(\gamma))}\right| \leq |\Gamma_1|\varepsilon(m+1,\delta) \leq \delta,
\end{equation*}
and so
\begin{equation*}
\|\nu\| \leq \left| \int{\phi \ast \mu_{\Gamma_1^\perp} \dd \mu}\right| + \delta \leq \|\mu\| + \delta = \|f\|_{B(\Gamma)}+\delta.
\end{equation*}
The result is proved.
\end{proof}

\section{A quantitative continuity result}\label{sec.qc}

The purpose of this section is to prove the following.
\begin{proposition}\label{prop.qc}
Suppose $G$ is a compact Hausdorff Boolean group with dual group $\Gamma$, $M \geq 1$, $\eta \in (0,1]$, $\epsilon \leq 1/8$, $V \leq \Gamma$ is finite, and $f \in B(\Gamma)$ has $\|f\|_{B(\Gamma)} \leq M$ and is $\epsilon$-almost-integer-valued.  Then there is a subgroup $U \leq V$ with $|V/U| \leq (2\eta^{-1})^{(2M)^{\newconstbig{qc}}}$ such that $f \ast \mu_U$ is $(\epsilon+\eta)$-almost-integer-valued.
\end{proposition}
We shall prove this proposition iteratively using the next lemma which is essentially \cite[Corollary 3.6]{croabasis::} adapted to our setting. This is proved by a technique introduced in \cite{crosis::}, and which can be implemented using the Marcinkiewicz--Zygmund inequality:

\begin{theorem}[Marcinkiewicz--Zygmund inequality, {\cite[Theorem 2, p231]{yaohan::}}]\label{thm.mzi}
Suppose that $p \in [2,\infty)$, and $Z_1,\dots,Z_k$ are independent random variables with $\E{Z_i}=0$ and $\E{|Z_i|^p}<\infty$. Then
\begin{equation*}
\E{\left|\sum_{i=1}^k{Z_i}\right|^p} \leq (\newconstbig{mzi}p)^{p/2}k^{p/2-1}\sum_{i=1}^k{\E{|Z_i|^p}}
\end{equation*}
\end{theorem}

\begin{lemma}\label{lem.csl}
Suppose $G$ is a compact Hausdorff Boolean group with dual group $\Gamma$, $M \geq 1$, $p \geq 2$, $\epsilon \in (0,1]$, $V \leq \Gamma$ is finite, $W\in \Gamma/V$, and $f \in B(\Gamma)$ has $\|f\|_{B(\Gamma)} \leq M$.  Then there is $U \leq V$ with $|V/U| = \exp(O(p\epsilon^{-2}))$ such that
\begin{equation*}
\|f\ast \mu_U-f\|_{L_p(\mu_W)} \leq \epsilon M.
\end{equation*}
\end{lemma}
\begin{proof}
Let $\mu \in M(G)$ be such that $f=\wh{\mu}$, and suppose $f \not \equiv 0$ and hence $\|\mu\|\neq 0$, since otherwise there is nothing to prove. Write $\dd \mu = g\dd \PP$ for some probability measure $\PP$ and some function $g$ with $|g(x)|=\|\mu\|$ for all $x \in G$.  Let $k=\lceil 16 \refconstbig{mzi} p \epsilon^{-2}\rceil$ (for reasons which will become clear), and $x_1,\dots,x_k$ be chosen independently at random from $G$ with probability measure $\PP$. Then
\begin{equation*}
\E{g(x_i)\langle x_i,\gamma\rangle}=\wh{\mu}(\gamma)=f(\gamma) \text{ and } \E{|g(x_i)\langle x_i,\gamma\rangle|^p}=\|\mu\|^p \leq M^p.
\end{equation*}
By the Marcinkiewicz--Zygmund inequality (Theorem \ref{thm.mzi}) applied to the random variables $Z_i:=g(x_i)\langle x_i,\gamma\rangle-f(\gamma)$, which by the above calculation have mean $0$ and $\E|Z_i|^p \leq 2^pM^p$ by Jensen's inequality, we have
\begin{equation*}
\E{\left|\frac{1}{k}\sum_{i=1}^k{g(x_i)\langle x_i,\gamma\rangle} - f(\gamma)\right|^p} \leq \left(2\sqrt{\refconstbig{mzi}}\right)^p(k^{-1}p)^{p/2}\|\mu\|^p\leq \left(\frac{1}{2}\epsilon M\right)^p.
\end{equation*}
By linearity
\begin{equation*}
\E{\frac{1}{|W|}\sum_{\gamma \in W}{\left|\frac{1}{k}\sum_{i=1}^k{g(x_i)\langle x_i,\gamma\rangle} - f(\gamma)\right|^p}} \leq \left(\frac{1}{2}\epsilon M\right)^p,
\end{equation*}
and hence there is a choice of $x_1,\dots, x_k \in G$ such that
\begin{equation*}
\|s - f\|_{L_p(\mu_W)} \leq \frac{1}{2}\epsilon M \text{ where } s(\gamma):=\frac{1}{k}\sum_{i=1}^k{g(x_i)\langle x_i,\gamma\rangle}.
\end{equation*}
Let $U:=\{\gamma \in V: \langle x_1,\gamma \rangle=1,\dots,\langle x_k,\gamma\rangle =1\}$. Since $G$ is Boolean, for any $x \in G$ the homomorphism $ V\rightarrow S^1; \gamma \mapsto \langle x,\gamma\rangle$ has image a subset of $\{\pm 1\}$ and hence kernel has index at most $2$. Hence $|V/U| \leq 2^k$ which has the required size.

Write $\tau_\lambda(g)(\gamma):=g(\gamma-\lambda)$. By design if $\lambda \in U$ then $\tau_\lambda(s)=s$, and since $U \leq V$ we also have $W+\lambda = W$. Hence for all $\lambda \in U$ we have
\begin{equation*}
\|s- \tau_\lambda(f)\|_{L_p(\mu_W)}=\|\tau_\lambda(s) - \tau_\lambda(f)\|_{L_p(\mu_W)} = \|s- f\|_{L_p(\mu_W)},
\end{equation*}
and so by the triangle inequality
\begin{equation*}
\|f- \tau_\lambda(f)\|_{L_p(\mu_W)}\leq \|s- \tau_\lambda(f)\|_{L_p(\mu_W)}+\|s- f\|_{L_p(\mu_W)}\leq \epsilon M.
\end{equation*}
Finally
\begin{equation*}
\|f -f \ast \mu_U\|_{L_p(\mu_W)} =\left\| \frac{1}{|U|}\sum_{\lambda \in U}{(f - \tau_\lambda(f))}\right\|_{L_p(\mu_W)} \leq \epsilon M
\end{equation*}
by the triangle inequality.
\end{proof}

\begin{proof}[Proof of Proposition \ref{prop.qc}]
We define subgroups $U_i \leq V$ iteratively; initialise with $U_0:=V$.  At stage $i$ suppose that 
\begin{equation}\label{eqn.wantfalse}
\|f - f\ast \mu_{U_i}\|_{L_p(\mu_{W_i})}>  \frac{1}{8}\text{ for some }W_i \in \Gamma/U_i.
\end{equation}
Apply Lemma \ref{lem.csl} to $f$ with the Lemma's $V$ equal to $U_i$; the Lemma's  $\epsilon$ equal to $\frac{1}{2^4M}$; and the Lemma's $p$ equal to $\log_2 (2M+2)\eta^{-1}\geq 2$. We get a subgroup $U_{i+1}\leq U_i$ with
\begin{equation*}
|U_i/U_{i+1}|\leq \exp(O(M^{2}p)) \text{ and }\|f\ast \mu_{U_{i+1}} - f\|_{L_p(\mu_{W_i})} \leq 2^{-4}.
\end{equation*}
By the triangle inequality we have
\begin{align}\nonumber 
\frac{1}{2^4} & < \|f - f\ast \mu_{U_i}\|_{L_p(\mu_{W_i})} - \|f - f\ast \mu_{U_{i+1}}\|_{L_p(\mu_{W_i})}\\ \label{eqn.lower} & \leq \| f\ast \mu_{U_i}- f\ast \mu_{U_{i+1}}\|_{L_p(\mu_{W_i})}\leq \|f \ast \mu_{U_i}-f\ast \mu_{U_{i+1}}\|_{B(\Gamma)}.
\end{align}
Since $U_0 \geq U_1 \geq U_2\geq \dots$, after $j$ iterations we have, recalling the notation for \hyperlink{def.ann}{annihilators},
\begin{equation*}
M  \geq \|f\|_{B(\Gamma)} \geq \sum_{i=0}^{j-1}{ |\mu|(U_{i+1}^\perp \setminus U_i^\perp)}=\sum_{i=0}^{j-1}{\|f\ast \mu_{U_{i+1}} - f \ast \mu_{U_i}\|_{B(\Gamma)}} \geq j\cdot \frac{1}{2^4}.
\end{equation*}
It follows that $j \leq 2^4M$ and hence the iteration terminates with some $U:=U_j \leq V$ with
\begin{equation*}
|V/U| \leq |U_0/U_1|\cdots |U_{j-1}/U_j| \leq \exp(O(M^3p))
\end{equation*}
 and such that the negation of (\ref{eqn.wantfalse}) holds. Given the choice of $p$, $|V/U|$ has a bound on its size of the required form.
 
 Suppose that $\lambda \in \Gamma$. By averaging and the negation of (\ref{eqn.wantfalse}), there is some $\gamma \in \lambda+U$ such that $|f(\gamma)-f \ast \mu_{U}(\gamma)|<\frac{1}{8}$. Since $f(\gamma)$ is within $\epsilon$ of an integer it follows from the triangle inequality that $f \ast \mu_U(\gamma)$ is within $(\epsilon + \frac{1}{8})$ of an integer. Since $f \ast \mu_U$ is constant on cosets of $U$ we conclude that $f \ast \mu_U(\lambda)=f\ast \mu_U(\gamma)$ is also within $(\epsilon + \frac{1}{8})$ of an integer, and hence $f \ast \mu_U$ is $(\epsilon + \frac{1}{8})$-almost-integer-valued.
 
Now
\begin{align*}
\mu_W(\{\gamma: f_\Z(\gamma) \neq (f \ast \mu_U)_\Z(\gamma)\})^{1/p} & \leq \|f_\Z - (f \ast \mu_U)_\Z\|_{L_p(\mu_W)}\\
& \leq \|f_\Z-f\|_{L_p(\mu_W)} + \|f-f \ast \mu_U\|_{L_p(\mu_W)}\\ &\qquad \qquad \qquad  + \|(f\ast \mu_U)-(f \ast \mu_U)_\Z\|_{L_p(\mu_W)}\\ & \leq \|f_\Z -f\|_\infty +\|f-f \ast \mu_U\|_{L_p(\mu_W)}  \\ &\qquad \qquad \qquad   + \|(f\ast \mu_U)-(f \ast \mu_U)_\Z\|_\infty\\ & \leq \epsilon + 2^{-4} + \left(\epsilon +\frac{1}{8}\right)<\frac{1}{2}.
\end{align*}
It follows that
\begin{equation*}
\mu_W(\{\gamma: f_\Z(\gamma) \neq (f \ast \mu_U)_\Z(\gamma)\})\leq 2^{-p}.
\end{equation*}
Writing $W=\lambda + U$ for some $\lambda \in \Gamma$ it follows that
\begin{align*}
|f\ast \mu_U(\lambda)-(f \ast \mu_U)_\Z(\lambda)| & \leq |(f - f_\Z) \ast \mu_U(\lambda)| + |(f_\Z-(f\ast \mu_U)_\Z)\ast \mu_U(\lambda)|\\ & \leq \epsilon + (2M+2)\mu_W\left(\left\{\gamma \in W: (f \ast \mu_U)_\Z(\gamma)\neq f_\Z(\gamma)\right\}\right).
\end{align*}
The result now follows given the choice of $p$.
\end{proof}

\section{Concentration on a subgroup}\label{sec.con}

The aim of this section is to identify group structure in the support of $f_\Z$ when $f \in B(\Gamma)$ is almost-integer-valued. To do this we use the concept of arithmetic connectivity introduced by Green in \cite{gresan::}. The arguments below are very similar to those in \cite[\S5]{gresan::} though we make use of recent refinements of the ingredients used there.

It is convenient to vary the definition of arithmetic connectivity in \cite[Definition 5.2]{gresan::} slightly: for $\Gamma$ an Abelian group we shall say that $A \subset \Gamma$ is \textbf{$m$-arithmetically connected} if for every $\gamma \in A^m$ there is $\tau \in \{0,1\}^m$ with $\|\tau\|_{\ell_1} \geq 2$ such that $\tau\cdot \gamma :=\tau_1\gamma_1+\cdots + \tau_d\gamma_d \in A$. 

\begin{proposition}\label{prop.ac}
Suppose $G$ is a compact Hausdorff Boolean group with dual group $\Gamma$, $M \geq 1$, $\epsilon \leq \exp(-\newconstbig{s}M)$, $f \in B(\Gamma)$ has $\|f\|_{B(\Gamma)}\leq M$ and is $\epsilon$-almost-integer-valued. Then there is an integer $m\leq \newconstbig{ac}M^2$ such that $\supp f_\Z$ is $m$-arithmetically connected.
\end{proposition}
\begin{proof}
First define $m$ as a function of $M$ by $m:=\lceil (2\exp(1/2)+2)^2 M^2\rceil$, and let $\refconstbig{ac}>1$ be such that $m \leq \refconstbig{ac}M^2$ for all $M \geq 1$. Secondly, let $\refconstbig{s}>1$ be such that $\exp(-\refconstbig{s}M) \leq \exp(-\sqrt{m})$ for all $M \geq 1$.

Let $\mu \in M(G)$ be such that $f=\wh{\mu}$, and since $G$ is Boolean the pairing $\langle x,\gamma\rangle$ is real-valued and so we may suppose that $\mu$ is a real-valued measure. 

Now, write $A:=\supp f_\Z$ and suppose, for a contradiction, that it is not $m$-arithmetically connected so there is $\gamma \in A^m$ with $\tau\cdot \gamma \not \in A$ whenever $\tau \in \{0,1\}^m$ has $\|\tau\|_{\ell_1} \geq 2$.

For each $1 \leq j \leq m$ let $z_j\in \{\pm 1\}$ be such that $z_j\widehat{\mu}(\gamma_j)=|\wh{\mu}(\gamma_j)|$, and define
\begin{equation*}
q(x):=\prod_{j=1}^m{\left(1+\frac{i}{\sqrt{m}}z_j\gamma_j(x)\right)} \text{ so that }\|q\|_\infty \leq \prod_{j=1}^m{\sqrt{1+\frac{1}{m}}} < \exp(1/2).
\end{equation*}
Now
\begin{equation*}
\int{q\dd\mu}=\widehat{\mu}(0_\Gamma) + \frac{i}{\sqrt{m}}\sum_{j=1}^m{z_j\widehat{\mu}(\gamma_j)} + \sum_{\substack{\tau \in \{0,1\}^m\\ \|\tau\|_{\ell_1} \geq 2}}{\left(\frac{i}{\sqrt{m}}\right)^{\|\tau\|_{\ell_1}}\cdot \prod_{j=1}^m{z_j^{\tau_j}} \cdot \widehat{\mu}(\tau\cdot \gamma)}.
\end{equation*}
Hence
\begin{equation*}
\left|\int{q\dd\mu} - \widehat{\mu}(0_\Gamma) - \frac{i}{\sqrt{m}}\sum_{j=1}^m{|\widehat{\mu}(\gamma_j)|}\right| \leq \sum_{l=2}^m{\binom{m}{l}\cdot \left(\frac{1}{\sqrt{m}}\right)^l\cdot \epsilon} \leq \exp(\sqrt{m})\epsilon \leq 1.
\end{equation*}
Taking just the imaginary part on the left gives
\begin{equation*}
\frac{1}{\sqrt{m}}\sum_{j=1}^m{|\wh{\mu}(\gamma_j)|}\leq \left|\Im \int{q\dd \mu} \right| + 1  \leq  \|q\|_\infty\|\mu\| +1<(\exp(1/2)+1)M.
\end{equation*}
Since $\gamma_1,\dots,\gamma_m\in A$ and $f$ is $\frac{1}{2}$-almost-integer-valued, we have $|\wh{\mu}(\gamma_j)| \geq \frac{1}{2}$ for all $1 \leq j \leq m$, and this contradicts our choice of $m$ giving the result.
\end{proof}

Our next lemma shows that arithmetically connected sets have to be fairly `thick', and applies this to almost-integer-valued functions in $B(\Gamma)$:
\begin{lemma}\label{lem.acweird}
Suppose that $G$ is a compact Hausdorff Boolean group with dual group $\Gamma$, $M \geq 1$, $d \geq 1$, $\epsilon \leq \exp(-\refconstbig{s}M)$, $f \in B(\Gamma)$ has $\|f\|_{B(\Gamma)} \leq M$ and is $\epsilon$-almost-integer-valued, and $\supp f_\Z$ contains $d$ independent elements. Then $\supp f_\Z$ contains at least $\frac{1}{2}\exp(\newconstlittle{weird}d/M^2)$ elements.
\end{lemma}
\begin{proof}
By Proposition \ref{prop.ac} we see that $A:=\supp f_\Z$ is $m=O(M^2)$-arithmetically connected.

Let $S:=(m-1)A\cup(m-2)A \cup \cdots A \cup \{0\}$, where $jA$ is the $j$-fold sum of $A$ with itself. We shall begin by showing that $S+A \subset S$: Suppose that $\gamma_{m} \in A$ and $\gamma \in (m-1)A$. Then $\gamma=\gamma_1+\cdots + \gamma_{m-1}$ for some $\gamma_1,\dots,\gamma_{m-1}\in A$. Since $A$ is $m$-arithmetically connected there is some $T \subset [m]$ with $m \geq |T| \geq 2$ such that $\gamma_*:=\sum_{t \in T}{\gamma_t} \in A$. Then 
\begin{equation*}
\gamma_m+\gamma = \sum_{t \not \in T}{\gamma_t} + \gamma_* \in (m-|T|+1)A \subset S
\end{equation*}
 by design of $S$. Of course if $\gamma \in j A$ for some $0 \leq j \leq m-2$ then $\gamma_m +\gamma \in (j+1)A \subset S$. It follows that $S+A \subset S$.

By induction it follows that $S + \langle A\rangle \subset S$ and hence $|S| \geq |\langle A\rangle| \geq 2^d$. On the other hand $|S| \leq m |A|^m$ (since $|A| \geq d \geq  |\{0\}|$) from which it follows that $|A| \geq 2^{\frac{d}{m}-1}$ giving the result.
\end{proof}

We now record two tools from additive combinatorics for which we need some notation: For $G$ a locally compact Hausdorff Abelian group with dual group $\Gamma$, and $f,g \in \ell_1(\Gamma)$ write
\begin{equation*}
f \ast g(\lambda)=\sum_{\gamma \in \Gamma}{f(\gamma) g(\lambda - \gamma)} \text{ and } f^\vee(x):=\sum_{\gamma \in \Gamma}{f(\gamma) \langle x,\gamma\rangle}.
\end{equation*}
Then the \textbf{additive energy} of a finite set $A \subset \Gamma$ is
\begin{equation*}
E(A):=\|1_A \ast 1_{-A}\|_{\ell_2(\Gamma)}^2= \int{|1_A^\vee(x)|^4\dd \mu_G(x)}.
\end{equation*}
This is a useful quantity in additive combinatorics, and a discussion of a closely related `two set version' may be found in \cite[Definition 2.8, p78]{taovu::}.

Additive energy is related to a property called small doubling via the Balog-Szemer{\'e}di-Gowers theorem. This is a result due qualitatively to Balog and Szemer{\'e}di \cite[Proposition, p264]{balsze::}, and then with the bounds of the next statement following from the proof of \cite[Proposition 12]{gow::4}. The theorem as stated below is a special case of \cite[Theorem 1.1]{sch::7}.
\begin{theorem}[Balog-Szemer{\'e}di-Gowers theorem]\label{thm.bsg} Suppose that $A$ is a finite subset of an Abelian group and $E(A) \geq \kappa |A|^3$. Then there is $A' \subset A$ with $|A'|\geq (2\kappa^{-1})^{-O(1)}|A|$ and $|A'-A'| \leq (2\kappa^{-1})^{O(1)}|A'|$.
\end{theorem}
This is often combined with Freiman's theorem for arbitrary Abelian groups, due to Green and Ruzsa \cite[Theorem 1.1]{greruz::0}, which can be used to describe the structure of finite sets $A$ with $|A-A| \leq K|A|$. In the case where $A$ is a subset of a Boolean group this is due to Ruzsa \cite[Theorem, p323]{ruz::01}. Recently a version of this theorem with essentially best-possible dependencies has been proved by Green, Gowers, Manners, and Tao in \cite[Theorem 1.2]{W.T.Gowers:2025aa} and we record this version for our work:
\begin{theorem}[Polynomial Freiman-Ruzsa theorem for Boolean groups]\label{thm.pfr} Suppose that $\Gamma$ is a finite discrete Boolean group and $\emptyset \neq A \subset \Gamma$ is finite with $|A+A| \leq K|A|$. Then there is $V\leq \Gamma$ such that $|V| \leq |A|$ and $A$ is covered by at most $2K^{O(1)}$ cosets of $V$.
\end{theorem}

With these tools we record the main result of this section:
\begin{proposition}\label{prop.bgstruct}
Suppose that $G$ is a compact Hausdorff Boolean group with dual group $\Gamma$, $M \geq 1$, $\epsilon \leq \exp(-\refconstbig{s}M)$, $U\leq \Gamma$ is finite, and $f \in B(\Gamma)$ has $\|f\|_{B(\Gamma)} \leq M$, is $\epsilon$-almost-integer-valued, and has $\supp f_\Z \neq \emptyset$. Then there is $V \leq U$ such that $\|f \ast \mu_V\|_\infty \geq \exp(-\newconstbig{t}M^2)$ and $|V| \geq \exp(-\newconstbig{r}M^2)|U\cap \supp f_\Z|$.
\end{proposition}
\begin{proof}
Let $\mu \in M(G)$ be such that $f=\wh{\mu}$. By Proposition \ref{prop.ac} there is a natural number $m \leq \refconstbig{ac}\|\mu\|^2$ such that $\supp f_\Z$ is $m$-arithmetically connected. Since $U \leq \Gamma$, every $\gamma \in U^m$ has $\tau\cdot \gamma \in U$ for all $\tau \in \{0,1\}^m$, and so we see that $A:=U \cap \supp f_\Z$ is also $m$-arithmetically connected.

The Fourier inversion formula tells us that
\begin{equation*}
1_A(\gamma)=\int{1_A^\vee(x)\langle x,\gamma\rangle \dd \mu_G(x)} \text{ for all }\gamma \in \Gamma,
\end{equation*}
which means for $\tau \in \{0,1\}^m$ we have
\begin{align*}
\sum_{\gamma \in U^m}{1_A(\gamma_1)\cdots 1_A(\gamma_m)1_A(\tau \cdot \gamma)}  &=  \int{\sum_{\gamma \in U^m}{1_A(\gamma_1)\cdots 1_A(\gamma_m)1_A^\vee(x) \langle x,\tau\cdot \gamma\rangle}\dd \mu_G(x)}\\ & = \int{\sum_{\gamma \in U^m}{\prod_{j=1}^m{1_A(\gamma_j)\langle x,\tau_j\gamma_j\rangle} 1_A^\vee(x)}\dd \mu_G(x)}\\
& = |A|^{m-\|\tau\|_{\ell_1}}\int{1_A^\vee(x)^{\|\tau\|_{\ell_1}+1}\dd \mu_G(x)}.
\end{align*}
Since $A$ is $m$-arithmetically connected we have the first inequality below, and then the above can be inserted to get
\begin{align*}
 |A|^m & \leq \sum_{\gamma \in U^m}{1_A(\gamma_1)\cdots 1_A(\gamma_m)\sum_{\tau \in \{0,1\}^m: \|\tau\|_{\ell_1} \geq 2}{1_A(\tau \cdot \gamma)}} \\ & \leq  \sum_{\tau \in \{0,1\}^m: \|\tau\|_{\ell_1} \geq 2}{|A|^{m-\|\tau\|_{\ell_1}}\int{|1_A^\vee(x)|^{\|\tau\|_{\ell_1}+1}\dd \mu_G(x)}}\\ & \leq 2^m|A|^{m-2}\int{|1_A^\vee(x)|^3\dd \mu_G(x)}\\ & \leq 2^m|A|^{m-\frac{3}{2}}\left(\int{|1_A^\vee(x)|^4\dd \mu_G(x)}\right)^{1/2}=2^m|A|^{m-\frac{3}{2}}E(A)^{1/2}.
 \end{align*}
 The passage between the third and fourth line is by the Cauchy-Schwarz inequality and Parseval's theorem.
 
This rearranges to give $E(A) \geq 4^{-m}|A|^3$. The Balog-Szemer{\'e}di-Gowers theorem (Theorem \ref{thm.bsg}) gives $A' \subset A$ such that $|A'| \geq \exp(-O(m))|A|$ and $|A'-A'| \leq \exp(O(m))|A'|$. Since $A'-A'=A'+A'$ in a Boolean group we can apply the Polynomial Freiman-Ruzsa theorem for Boolean groups (Theorem \ref{thm.pfr}) to get $W \leq U$ with $|W| \leq |A'|$ such that $A'$ is covered by $\exp(O(m))$ cosets of $W$. By averaging there is a coset $\gamma+W$ of $W$ such that $|A' \cap (\gamma+W)| \geq \exp(-O(m))|A'|\geq \exp(-O(m))|W|$.

Since $|f(x)|^2 \geq |f_\Z(x)(1 - \epsilon)|^2 \geq \frac{1}{4}$ for all $x \in A$ we have
\begin{equation*}
\int{\sum_{\lambda \in \gamma+W}{\overline{f(\lambda)}\langle x,\lambda \rangle} \dd \mu(x)} = \sum_{\lambda \in \gamma+W}{|f(\lambda)|^2} \geq \frac{1}{4}\cdot \exp(-O(m))|W|.
\end{equation*}
By averaging there is some $x_0 \in G$ such that
\begin{equation*}
\left|\sum_{\lambda \in \gamma+W}{\overline{f(\lambda)}\langle x_0,\lambda \rangle} \right| \geq\frac{1}{4\|\mu\|}\cdot \exp(-O(m))|W|.
\end{equation*}
Let $V\leq \{\lambda \in W: \lambda(x_0)=1\}$ have index $2$ in $W$ (this is fixed by $x_0$ unless $x_0$ is the identity), and write $\gamma+W = (\gamma_0+V) \sqcup (\gamma_1+V)$ so that
\begin{equation*}
\left|\sum_{\lambda \in \gamma_0+V}{\overline{f(\lambda)}} \right| +\left|\sum_{\lambda \in \gamma_1+V}{\overline{f(\lambda)}} \right|  \geq \frac{1}{4\|\mu\|}\cdot \exp(-O(m))|W|.
\end{equation*}
By averaging it follows that $|f \ast \mu_V(\gamma_i)| \geq \frac{1}{4\|\mu\|}\cdot \exp(-O(m)) \geq \exp(-O(M^2))$ for some $i \in \{0,1\}$, and in particular $\|f \ast \mu_V\|_\infty \geq \exp(-O(M^2))$. Finally,
\begin{equation*}
|V| \geq \frac{1}{2}|W| \geq \frac{1}{2}|A' \cap (\gamma+W)| \geq \exp(-O(m))|A'| \geq \exp(-O(M^2))|A|
\end{equation*}
 as required.
\end{proof}

\bibliographystyle{halpha}

\bibliography{references}

\end{document}